\documentclass[11pt]{amsart}

\usepackage{amsmath, amsfonts, amssymb,amsthm}
\usepackage{amstext}
\usepackage{mathrsfs}
\usepackage{float,epsf,subfigure}
\usepackage[all,cmtip]{xy}
\usepackage{hyperref}
\usepackage{algorithm}
\usepackage{algorithmic}
\usepackage{mathtools}
\usepackage{float}
\usepackage{bm}

\makeatletter
\@namedef{subjclassname@2020}{\textup{2020} Mathematics Subject Classification}
\makeatother

\newtheorem{theorem}{Theorem}[section]

\newtheorem{def-thm}[theorem]{Definition-Theorem}
\newtheorem{lemma}[theorem]{Lemma}

\newtheorem{example}[theorem]{Example}

\newtheorem*{tha}{Theorem A}

\newtheorem{theoremalpha}{Theorem}

\theoremstyle{plain}
\theoremstyle{definition}

\def\ord{{\rm{ord}}}

\newcommand{\C}{\mathbb{C}}

\newcommand{\dd}{\mathrm{d}}

\begin{document}

\title[]{A classification of admissible meromorphic solutions
of the Schwarzian differential equation $S_w=R(z,w)$}
\author{D. H. Zhao, J. Zhang and L. W. Liao}

\address{School of Mathematics, Nanjing University, Nanjing 210093, P. R. China, }
\email{donghaizhao2021@163.com}

\address{School of Mathematics, China University of Mining and Technology, \mbox{Xuzhou} 221116, P. R. China}
\email{zhangjie1981@cumt.edu.cn}

\address{School of Mathematics, Nanjing University, Nanjing 210093, P. R. China}
\email{maliao@nju.edu.cn}


\begin{abstract}
Ishizaki~\cite{Ishizaki97} gave four alternatives for admissible meromorphic
solutions of the Schwarzian differential equation $S_w=R(z,w)$.
Using the method of Liu~\cite{Liu}, we reduce these four alternatives
to three. We give exact formulas for the two families of solutions
in the quadratic case.
\end{abstract}

\maketitle

\section{Introduction}

Ishizaki \cite[pp.~67--69]{Ishizaki97} showed that an
admissible meromorphic solution of $S_w=R(z,w)$ satisfies a first-order
differential equation unless the Schwarzian equation has one
of two special forms. The first-order equation is either a
Riccati equation or an equation quadratic in $w'$. In this
paper we refine Ishizaki's classification by giving explicit
formulas for the solutions in the quadratic case.

A Riccati equation expresses $w'$ as a polynomial in $w$.
Differentiating twice shows that $w''$ and $w'''$ are also
polynomials in $w$, so $S_w$ is rational in $w$. Solving a
quadratic equation for $w'$ introduces a square root. What
restrictions on the coefficients follow if $S_w$ is still
rational in $w$?

We consider the Schwarzian equation
\begin{equation}\label{eq:schwarzian}
 \begin{aligned}
 S_w
 &=\left(\frac{w''}{w'}\right)'
   -\frac12\left(\frac{w''}{w'}\right)^2\\
 &=\frac{w'''}{w'}-\frac32\left(\frac{w''}{w'}\right)^2\\
 &=R(z,w)=\frac{P(z,w)}{Q(z,w)}
 \end{aligned}
\end{equation}
and the first-order equation
\begin{equation}\label{eq:e7}
             (w')^2+2B(z,w)w'+A(z,w)=0 .
\end{equation}
Here $S_w$ denotes the Schwarzian derivative of $w$ with respect
to $z$. The functions $P,Q,A,B$ are polynomials in $w$ with
meromorphic coefficients on $\C$, and $P$ and $Q$ are relatively
prime.

A meromorphic function $c$ is \emph{small with respect to} $w$ if
\begin{equation}\label{eq:small}
 T(r,c)=o(T(r,w))\quad(r\to\infty,\ r\notin E),\qquad
 \int_{E\cap[1,\infty)}\dd r<\infty .
\end{equation}
We use this convention on exceptional radii throughout.
A solution $w$ of a differential equation is \emph{admissible}
if it is single-valued, transcendental and meromorphic on $\C$
and all coefficients of the equation are small with respect to $w$.

Ishizaki \cite[Theorems~1--3, pp.~261--262]{Ishizaki91} studied
$S_w^m=R(z,w)$ for positive integers $m$. He proved that the
existence of an admissible solution implies
$\max\{\deg_w P,\deg_w Q\}\le 4m$ and determined the possible
forms of $Q$. When $R$ is independent of $z$, he reduced the
equation to six forms by constant M\"obius transformations.
For $m=1$, Ishizaki \cite[Theorem~1.1, pp.~68--69]{Ishizaki97}
obtained the following result, which allows $R$ to depend on $z$.

\begin{tha}
Suppose that the Schwarzian equation \eqref{eq:schwarzian}
possesses an admissible solution $w(z)$. Then $w(z)$ satisfies
a Riccati equation, a first order differential equation of the
form \eqref{eq:e7}, or the equation \eqref{eq:schwarzian} is
one of the following forms:
\begin{align}
 S_w&=\frac{P(z,w)}{(w+b(z))^2},\label{eq:moving}\\
 S_w&=c(z),\label{eq:independent}
\end{align}
where $b(z)$, $c(z)$ are small functions with respect to $w(z)$.
In the case $w(z)$ satisfies a first order differential equation
\eqref{eq:e7}, by a suitable transformation $u=1/(w-\tau)$,
$\tau\in\C$, we see that $u(z)$ satisfies a first order
differential equation of the form \eqref{eq:e7} with
$\deg_u B(z,u)\leq1$, $\deg_u A(z,u)=3$.
\end{tha}

Liu~\cite[Theorem~1.2 and Section~4]{Liu} showed that every
admissible solution of \eqref{eq:moving} satisfies a Riccati
equation. We use his method in Lemma~\ref{lem:liu-small} to
reduce the four alternatives in Theorem~A to three.

We focus on the quadratic case \eqref{eq:e7}, which
Liu~\cite[p.~3]{Liu} denotes by (E.7) with the factor $2$
absorbed into $B$.

Under the degree conditions in Theorem~A, Ishizaki
\cite[Theorem~1.2, p.~69]{Ishizaki97} reduced the first-order
equation alone to four normal forms. His M\"obius transformations
may have coefficients that are small with respect to the solution
and vary with $z$. Such transformations need not preserve the
Schwarzian derivative. We therefore use only the constant
M\"obius transformation $u=1/(w-\tau)$ from Theorem~A. By
Lemma~\ref{lem:mobius} and the first main theorem,
\[
 S_u=S_w,\qquad T(r,u)=T(r,w)+O(1).
\]
Thus $u$ and $w$ have the same small functions.

Write $R_0$ for the original right-hand side of
\eqref{eq:schwarzian}. Since $w=\tau+1/u$, the two equations
in the new variable are
\[
 \begin{aligned}
 &(u')^2+2B(z,u)u'+A(z,u)=0,\\
 &S_u=R(z,u)=R_0(z,\tau+1/u)=\frac{P(z,u)}{Q(z,u)}.
 \end{aligned}
\]
Here $A,B,P,Q$ denote the transformed polynomials.
We take $P$ and $Q$ relatively prime with $Q$ monic in $u$.
By Theorem~A,
\begin{equation}\label{eq:degrees}
 \begin{aligned}
 B(z,u)&=b_1(z)u+b_0(z),\\
 A(z,u)&=a_3(z)u^3+a_2(z)u^2+a_1(z)u+a_0(z),\qquad a_3\not\equiv0 .
 \end{aligned}
\end{equation}
In Theorem~\ref{thm:quadratic}, an \emph{admissible solution of
\eqref{eq:e7}} is a single-valued transcendental meromorphic
function $u$ on $\C$ satisfying both equations. All coefficients
of $A,B,P,Q$ must be small with respect to $u$.

The degree conditions in \eqref{eq:degrees} allow a nonzero
mixed term and roots of $A(z,u)$ that vary with $z$. We show
that both signs in
\[
 u'=-B(z,u)\pm\sqrt{B(z,u)^2-A(z,u)}
\]
must give the same rational function $R(z,u)$ for $S_u$.
It follows that $B(z,u)\equiv0$ and that all roots of $A(z,u)$
are constant. The multiplicities of these roots determine which
of the following two formulas gives $u$.

\begin{theoremalpha}\label{thm:quadratic}
Let $u$ be an admissible solution of \eqref{eq:e7} with
coefficients as in \eqref{eq:degrees}. Set $a(z)=-a_3(z)$,
where $a_3(z)$ is the coefficient of $u^3$ in $A(z,u)$.
Then $B(z,u)\equiv0$ and $a$ is meromorphic and small with
respect to $u$. Exactly one of the following cases occurs.
\begin{enumerate}
\item For pairwise distinct constants $e_1,e_2,e_3\in\C$,
\[
 A(z,u)=-a(z)(u-e_1)(u-e_2)(u-e_3).
\]
The corresponding solution is
\begin{equation}\label{eq:ell}
 u(z)=e+4\wp\!\left(C+\int_{z_*}^{z}\sqrt{a(\zeta)}\,\dd\zeta
                    \,;g_2,g_3\right),
\end{equation}
where $e=(e_1+e_2+e_3)/3$ and $\wp$ is the Weierstrass elliptic
function. Its invariants $g_2,g_3$ are determined by
\[
 (u-e_1)(u-e_2)(u-e_3)=(u-e)^3-4g_2(u-e)-16g_3
\]
and satisfy $g_2^3-27g_3^2\ne0$.

\item For distinct constants $r_0,s_0\in\C$,
\[
 A(z,u)=-a(z)(u-r_0)^2(u-s_0).
\]
The corresponding solution is
\begin{equation}\label{eq:double}
 u(z)=s_0+(r_0-s_0)\tanh^2\!\left(
 C+\frac12\int_{z_*}^{z}\sqrt{(r_0-s_0)a(\zeta)}\,\dd\zeta
 \right),
\end{equation}
where $\tanh$ denotes the hyperbolic tangent.
\end{enumerate}
In both cases, $z_*$ is a fixed point at which $a$ is finite
and nonzero. The integration constant $C\in\C$ is chosen so that
the formula defines a single-valued meromorphic function $u$
on $\C$.
\end{theoremalpha}

\begin{example}[A rational coefficient]
\leavevmode
\[
 a(z)=9z,\qquad u(z)=4\wp(2z^{3/2};1,0).
\]
\end{example}

\begin{example}[A transcendental small coefficient]
\leavevmode
\[
 a(z)=\frac{e^{2z}}{e^z-1},\qquad u(z)=\tanh^2\sqrt{e^z-1}.
\]
\end{example}

In the first example $a(z)$ is rational, and in the second it is
transcendental and small with respect to $u$. In both examples
the square root in the integral is multivalued, yet the resulting
solution is single-valued and meromorphic on $\C$.

Combining Theorem~A, Theorem~\ref{thm:quadratic} and
Lemma~\ref{lem:liu-small}, we obtain the following classification.

\begin{theoremalpha}\label{thm:classification}
The following three cases cover all admissible meromorphic
solutions $w$ of \eqref{eq:schwarzian}.
\begin{enumerate}
\item The function $w$ satisfies a Riccati equation
\[
             w'=\alpha(z)w^2+\beta(z)w+\gamma(z),
\]
where $\alpha,\beta,\gamma$ are small with respect to $w$.

\item Equation \eqref{eq:schwarzian} has the form
\eqref{eq:independent}, that is, $S_w=c(z)$ with $c$ small
with respect to $w$.

\item For some constant $\tau\in\C$,
\[
                         w=\tau+\frac1u,
\]
where $u$ is as in Theorem~\ref{thm:quadratic}.
\end{enumerate}
\end{theoremalpha}

For the notation and basic results of Nevanlinna theory, we refer
to Laine \cite[Chapter~2]{Laine}.

\section{Lemmas}

\begin{lemma}[{\cite[Theorem~2.3.3 and Remark~1, pp.~35--36]{Laine}}]
\label{lem:log}
Let $f$ be a transcendental meromorphic function on $\C$. Outside
a set of radii of finite linear measure,
\[
 m\left(r,\frac{f'}f\right)=O\big(\log^+ T(r,f)+\log r\big).
\]
\end{lemma}

\begin{lemma}[Valiron--Mohon'ko, {\cite[Corollary~2.2.7, p.~34]{Laine}}]
\label{lem:vm}
Let $u$ be transcendental and meromorphic on $\C$. If $L(z,u)$
is a polynomial of degree $d\ge1$ in $u$ whose coefficients are
small with respect to $u$, then
\[
              T(r,L(z,u))=dT(r,u)+o(T(r,u)).
\]
\end{lemma}

\begin{lemma}[He and Laine, {\cite[Corollary~2, p.~395]{HeLaine}}]
\label{lem:he}
Let $a\not\equiv0$ be meromorphic on $\C$.
The equation $(v')^2=a(z)v$ has no transcendental meromorphic
solution on $\C$ for which $a$ is small with respect to $v$.
\end{lemma}

\begin{lemma}[{\cite[Theorem~10.1.2, p.~376]{Hille}}]\label{lem:mobius}
Let $f$ be nonconstant and meromorphic. For constants $a,b,c,d$
with $ad-bc\ne0$,
\[
 S_{(af+b)/(cf+d)}=S_f.
\]
\end{lemma}

\begin{lemma}[{\cite[(11.3.4), p.~417]{Hille}}]
\label{lem:ell}
Suppose that $4w^3-g_2w-g_3$ has three distinct roots.
Then every nonconstant local solution of
\[
 (w')^2=4w^3-g_2w-g_3
\]
is of the form $w(z)=\wp(z+C)$, where $C$ is a constant.
\end{lemma}

For convenience, we give Liu's proof \cite[Lemma~3.4, pp.~7--8]{Liu}
adapted to small meromorphic coefficients.

\begin{lemma}\label{lem:liu-small}
Let $m$ be a positive integer and let $u$ be a transcendental
meromorphic function on $\C$ satisfying
\begin{equation}\label{eq:liu-power}
 S_u^m=\frac{P_0(z,u)}{(u+b(z))^{2m}},\qquad
 P_0(z,-b)\not\equiv0,
\end{equation}
where $P_0(z,u)$ is a polynomial in $u$. Suppose that $b$ and
the coefficients of $P_0$ are small with respect to $u$.
Then $b$ is nonconstant,
$\deg_u P_0\le2m$, and $u$ satisfies a Riccati equation
\begin{equation}\label{eq:liu-riccati}
             u'=\alpha(z)(u+b)^2+\beta(z)(u+b)
\end{equation}
with $\alpha,\beta$ small with respect to $u$. This includes the
linear case $\alpha\equiv0$.
\end{lemma}

\setlength{\parskip}{3pt plus 1pt minus 1pt}
\addtolength{\abovedisplayskip}{-2pt}
\addtolength{\belowdisplayskip}{-2pt}
\begin{proof}
Let $d=\deg_u P_0$. Write $S(r,u)$ for any quantity that is
$o(T(r,u))$. By Lemma~\ref{lem:log} and
\cite[Corollary~2.3.5, p.~37]{Laine},
\[
 m\left(r,S_u\right)
 =m\left(r,\frac{u''}{u'}\left(\frac{u'''}{u''}
                 -\frac32\frac{u''}{u'}\right)\right)=S(r,u).
\]
By \eqref{eq:liu-power},
\begin{equation}\label{eq:liu-count}
 \frac{P_0(z,-b)}{u+b}=(u+b)^{2m-1}S_u^m
 -\frac{P_0(z,u)-P_0(z,-b)}{u+b}.
\end{equation}
The last quotient is a polynomial in $u+b$ with small coefficients.
On $|u+b|\le1$ this gives $m(r,1/(u+b))=S(r,u)$. Hence
$N(r,1/(u+b))=T(r,u)+S(r,u)$.

We omit poles of $b$ and of the coefficients of $P_0$, and
zeros of $P_0(z,-b)$ and of the leading coefficient of $P_0$.
Their reduced counting function is $S(r,u)$.
At a zero of $u+b$ the first term on the
right of \eqref{eq:liu-count} has at most a simple pole, since
$S_u$ has at most a double pole by its definition
in \eqref{eq:schwarzian}.
Hence by \eqref{eq:liu-count} the omitted zeros of $u+b$
contribute only $S(r,u)$ even with multiplicities.

It follows from \eqref{eq:liu-power} that almost all zeros of
$u+b$ are zeros of $u'$. Comparing pole orders gives
$2m\ord_{z_0}(u+b)=2m$ at each such zero. Hence $b$ is
nonconstant, since $b'(z_0)=(u+b)'(z_0)\ne0$. We may now
omit the zeros of $b'$ as well.

Let $z_0$ be such a zero of $u+b$, and let
\[
 \begin{aligned}
 u(z)+b(z)&=c_1(z-z_0)+c_2(z-z_0)^2+\cdots,\\
 b(z)&=b_0+b_1(z-z_0)+b_2(z-z_0)^2+\cdots
 \end{aligned}
\]
be their Taylor expansions at $z=z_0$. Thus, we have
\[
 \begin{aligned}
 u(z)&=-b_0+(c_k-b_k)(z-z_0)^k
                 +(c_{k+1}-b_{k+1})(z-z_0)^{k+1}+\cdots,\\
 u'(z)&=k(c_k-b_k)(z-z_0)^{k-1}
             +(k+1)(c_{k+1}-b_{k+1})(z-z_0)^k+\cdots,
 \end{aligned}
\]
where $k-1$ $(k\ge2)$ is the multiplicity of the zero of $u'$
at $z_0$. Therefore, we obtain $c_j=b_j$ $(1\le j\le k-1)$
and the Laurent expansion
\[
 \begin{aligned}
 S_u^m
 &=\left(\frac{1-k^2}{2}\right)^m(z-z_0)^{-2m}\\
 &\quad+\frac{2m}{k}\left(\frac{1-k^2}{2}\right)^m
 \frac{c_{k+1}-b_{k+1}}{c_k-b_k}(z-z_0)^{-2m+1}+\cdots .
 \end{aligned}
\]
On the other hand, from the right side of \eqref{eq:liu-power},
we see that
\[
 \begin{aligned}
 \frac{P_0(z,u)}{(u+b)^{2m}}
 &=\frac{P_0(z_0,-b_0)}{c_1^{2m}}(z-z_0)^{-2m}\\
 &\quad+\frac{P_1(z_0,-b_0)b_1-2mP_0(z_0,-b_0)c_2}
 {c_1^{2m+1}}(z-z_0)^{-2m+1}+\cdots,
 \end{aligned}
\]
where $P_1$ is obtained by differentiating only the coefficients
of $P_0$, since $u'(z_0)=0$. Hence, we obtain
\begin{align}
 \left(\frac{1-k^2}{2}\right)^m
 &=\frac{P_0(z_0,-b_0)}{c_1^{2m}},\label{eq:liu-leading}\\
 \frac{2m}{k}\left(\frac{1-k^2}{2}\right)^m
 \frac{c_{k+1}-b_{k+1}}{c_k-b_k}
 &=\frac{P_1(z_0,-b_0)b_1-2mP_0(z_0,-b_0)c_2}
 {c_1^{2m+1}}.\label{eq:liu-next}
\end{align}

Define now
\[
 \begin{aligned}
 h_1(z)&=\left(\frac1{(b')^m(u+b)}+\gamma_1\right)^2
 +\left(\frac1{(b')^{2m+1}(u+b)}\right)'
 +\frac{(-3/2)^m}{b'P_0(z,-b)}\frac{u'}{(u+b)^2}\\
 &=\gamma_1^2+\frac1{b'}\left(\frac{(-3/2)^m}{P_0(z,-b)}
 -\frac1{(b')^{2m}}\right)\frac{u'}{(u+b)^2},
 \end{aligned}
\]
where $\gamma_1=mb''/(b')^{m+2}+b''/(2(b')^{m+2})$. If
\[
 \frac1{(b')^{2m}}-\frac{(-3/2)^m}{P_0(z,-b)}\not\equiv0,
\]
then almost all poles of $h_1$ must be zeros of $u+b$, since
$u'/(u+b)^2$ is regular at poles of $u$ where $b$ is finite.
If $k=2$, then by \eqref{eq:liu-leading} we have
\[
 \begin{aligned}
 h_1&=\left(\frac1{b_1^{m+1}(z-z_0)}
       +\frac{b_2-c_2}{b_1^{m+2}}+O(z-z_0)\right)^2\\
 &\quad-\frac1{b_1^{2m+2}(z-z_0)^2}
       +\frac{2(c_2-b_2)}{b_1^{2m+3}(z-z_0)}+O(1)=O(1).
 \end{aligned}
\]
If $k>2$, then $z_0$ is an analytic point of $u'/(u+b)^2$
and $c_2=b_2$. Hence $N(r,h_1)=S(r,u)$. Since
\[
 \frac{u'}{(u+b)^2}=\frac{u'+b'}{u+b}\frac1{u+b}
                    -\frac{b'}{(u+b)^2},
\]
Lemma~\ref{lem:log} gives $m(r,h_1)=S(r,u)$. Thus
$u'/(u+b)^2$ is small with respect to $u$. This gives
\eqref{eq:liu-riccati} with $\beta=0$.

If
\[
 \frac1{(b')^{2m}}-\frac{(-3/2)^m}{P_0(z,-b)}\equiv0,
\]
then \eqref{eq:liu-leading} gives $(k^2-1)^m=3^m$, so $k=2$.
By \eqref{eq:liu-power} almost all zeros of $u'$ are zeros of
$u+b$ and hence simple. Define
\[
 h_2(z)=\frac{u''}{u'}-\lambda\frac{u'+b'}{u+b}
       +(\lambda-1)\frac{b'}{u+b},\qquad
 \lambda=\begin{cases}
  2,&d\le2m,\\
  d/(2m),&d>2m.
 \end{cases}
\]
For $d\le2m$ this is \cite[(3.7)]{Liu}. At $z_0$ the residue
is $1-\lambda+(\lambda-1)=0$. At a pole of $u$ of order $n$
outside the omitted set, \eqref{eq:liu-power} gives $n=1$ if
$d\le2m$ and $(d-2m)n=2m$ otherwise. Indeed, by
Lemma~\ref{lem:mobius}, $S_u=S_{1/u}$ is regular for $n=1$
and has a double pole for $n>1$. Thus the residue is
$-(n+1)+\lambda n=0$. The logarithmic derivatives have only
simple poles. Hence $N(r,h_2)=S(r,u)$ and Lemma~\ref{lem:log}
gives $T(r,h_2)=S(r,u)$.

From \eqref{eq:liu-leading} and \eqref{eq:liu-next} we obtain
\[
 \frac{c_3-b_3}{c_2-b_2}
 =\frac{P_1(z_0,-b_0)}{mP_0(z_0,-b_0)}-\frac{2c_2}{b_1}.
\]
Taking constant terms gives
\[
 \begin{aligned}
 h_2(z_0)&=\frac32\frac{c_3-b_3}{c_2-b_2}
 -\lambda\frac{c_2}{b_1}+(\lambda-1)\frac{2b_2-c_2}{b_1}\\
 &=\frac{3P_1(z_0,-b_0)}{2mP_0(z_0,-b_0)}
  +\frac{2(\lambda-1)b_2-2(\lambda+1)c_2}{b_1}.
 \end{aligned}
\]
Hence $c_2=\gamma_2(z_0)$, where
\[
 \gamma_2=\frac{1}{2(\lambda+1)}
 \left[(\lambda-1)b''+b'\left(\frac{3P_1(z,-b)}{2mP_0(z,-b)}
 -h_2\right)\right]
\]
is small with respect to $u$. Put
\[
 \beta=\frac{2\gamma_2-b''}{b'},\qquad
 \alpha=\frac{u'-\beta(u+b)}{(u+b)^2}.
\]
Since $b_1\beta(z_0)=2(c_2-b_2)$, the numerator of $\alpha$
vanishes to order at least two at $z_0$. As for $h_1$,
$N(r,\alpha)+m(r,\alpha)=S(r,u)$. This proves \eqref{eq:liu-riccati}.

Finally, \eqref{eq:liu-riccati} makes $S_u$ rational in $u$
with small coefficients. If $\alpha\not\equiv0$, then
\[
 \left(\frac1u\right)'=-\alpha\left(1+\frac bu\right)^2
                       -\frac{\beta}{u}\left(1+\frac bu\right).
\]
The first three derivatives of $1/u$ are polynomials in $1/u$,
and the first has nonzero constant term $-\alpha$. Hence
$S_u=S_{1/u}$ is regular at $1/u=0$ by Lemma~\ref{lem:mobius}.
If $\alpha\equiv0$, then $u'=\beta(u+b)$ and
\[
 \frac{u''}{u'}=\frac{\beta'}{\beta}+\beta+\frac{b'}{u+b},
 \qquad
 \left(\frac{b'}{u+b}\right)'=
 \frac{b''-\beta b'}{u+b}-\frac{(b')^2}{(u+b)^2}.
\]
Thus $S_u$ is bounded as $u\to\infty$ in either case.
By Lemma~\ref{lem:vm}, \eqref{eq:liu-power} is an identity of
rational functions in $u$ after substitution of \eqref{eq:liu-riccati}.
Hence $d\le2m$.
\end{proof}

\section{Proof of Theorem~\ref{thm:quadratic}}

Let $u$ be an admissible solution. The coefficients of $A,B,P,Q$
are small with respect to $u$. Their derivatives are also small
by \cite[Corollary~2.3.5, p.~37]{Laine}. By Lemma~\ref{lem:vm},
no nonzero polynomial in $u$ with small coefficients can vanish
identically along this solution.

Completing the square in \eqref{eq:e7} gives
\begin{equation}\label{eq:roots}
 \begin{aligned}
 (u'+B(z,u))^2&=B(z,u)^2-A(z,u),\\
 u'&=-B(z,u)\pm\sqrt{B(z,u)^2-A(z,u)}.
 \end{aligned}
\end{equation}
By \eqref{eq:degrees}, $B^2-A$ is cubic in $u$ with leading
coefficient $a=-a_3$. Thus $u'+B\not\equiv0$.

We first show that both signs in \eqref{eq:roots} give the same
$S_u$. In the next two identities, primes on $A$ and $B$ denote
ordinary derivatives along the solution. For example,
$B'=b_1'u+b_1u'+b_0'$. Differentiating \eqref{eq:e7} twice gives
\[
 \begin{aligned}
 2(u'+B)u''&=-2B'u'-A',\\
 2(u'+B)u'''&=-2(u'')^2-4B'u''-2B''u'-A''.
 \end{aligned}
\]
Since $A''$ and $B''$ involve no derivative beyond $u''$, we
can solve successively for $u''$ and $u'''$ as rational functions
of $u,u'$. Substitute them in
\[
 Q(z,u)\bigl(2u'u'''-3(u'')^2\bigr)=2P(z,u)(u')^2.
\]
Clear powers of $u'+B$ and use $(u')^2=-2Bu'-A$ repeatedly.
The resulting equation has the form
\[
                   F(z,u)+G(z,u)u'=0,
\]
where $F,G$ are polynomials in $u$ with small coefficients.
If $G$ were a nonzero polynomial, Lemma~\ref{lem:vm} would give
$G(z,u(z))\not\equiv0$. Thus $u'=-F/G$ along the given solution.
Substituting in \eqref{eq:roots} and applying Lemma~\ref{lem:vm}
again, we would obtain the polynomial identity
\[
                   (BG-F)^2=G^2(B^2-A).
\]
This is impossible, since the right side has odd degree
$2\deg_u G+3$ and the left
side is a square. Hence $G$ vanishes identically, and so does
$F$ by Lemma~\ref{lem:vm}.

Consequently, every nonconstant local solution of either branch
of \eqref{eq:roots} with $u'+B\not\equiv0$ satisfies
\begin{equation}\label{eq:local-schwarzian}
                       Q(z,u)S_u=P(z,u).
\end{equation}
We can reverse the calculation where $u'(u'+B)\ne0$. The
identity extends across isolated zeros by meromorphic continuation.

We can now vary the initial value of a local solution. Choose a
disk where $a\ne0$ and all coefficients are holomorphic, including
those in a B\'ezout identity for $P,Q$. Thus $P(z,u)$ and $Q(z,u)$
have no common root for any $z$ in the disk. Shrink the disk
so that the distinct roots of $A$ are holomorphic and disjoint,
with fixed multiplicities. This follows by applying the implicit
function theorem to the square-free part of $A$ away from its
coefficient poles and the zeros of its discriminant.

Fix $z_0$ in the disk. Substituting $u=v^{-2}$ and $u'=-2v'/v^3$
in \eqref{eq:roots} gives
\[
 (2v'-b_1v-b_0v^3)^2
 =a+(b_1^2-a_2)v^2+(2b_1b_0-a_1)v^4+(b_0^2-a_0)v^6.
\]
Taking a holomorphic square root near $(z_0,0)$ gives
\begin{equation}\label{eq:v-first}
              v'=\frac{\sqrt a}{2}+\frac{b_1}{2}v+O(v^2).
\end{equation}
The holomorphic initial value theorem gives a local solution
with $v(z_0)=t$ for each sufficiently small $t$. These solutions
depend holomorphically on $(z,t)$. For $t\ne0$ small, both $v'$
and $2v'-b_1v-b_0v^3$ are nonzero at $z_0$, so
\eqref{eq:local-schwarzian} applies to $v^{-2}$.

In the expansions below we differentiate with respect to $z$
along these solutions. Each remainder $O(v^j)$ is $v^j$ times
a holomorphic function of $(z,t)$. Its derivative is $O(v^{j-1})$
for $j\ge1$, since $v'$ is bounded. We compare Laurent
coefficients in $t$ only after setting $z=z_0$.

For any constant $c$, the logarithmic derivative of
$(c+v^{-2})'$ gives
\[
 \frac{(c+v^{-2})''}{(c+v^{-2})'}
 =\frac{v''}{v'}-3\frac{v'}v .
\]
Using $(v'/v)'=v''/v-(v'/v)^2$ in \eqref{eq:schwarzian} yields
\begin{equation}\label{eq:v-schwarzian}
            S_{c+v^{-2}}=S_v-\frac32\left(\frac{v'}v\right)^2.
\end{equation}
Here $S_v$ is holomorphic since $v'\ne0$ near $(z_0,0)$.
For fixed $c$ and small $t\ne0$, $Q(z_0,c+t^{-2})\ne0$ since
$Q$ is monic. By \eqref{eq:v-first} and \eqref{eq:v-schwarzian} with $c=0$,
\[
 \begin{aligned}
 R(z_0,t^{-2})
 &= S_v(z_0)-\frac32
 \left(\frac{\sqrt{a(z_0)}}{2t}+\frac{b_1(z_0)}2+O(t)\right)^2\\
 &=-\frac{3a(z_0)}{8t^2}
   -\frac{3b_1(z_0)\sqrt{a(z_0)}}{4t}+O(1).
 \end{aligned}
\]
The left side is an even rational function of $t$. Its
coefficient of $t^{-1}$ is zero, so $b_1(z_0)=0$. Since $z_0$
was arbitrary, $b_1\equiv0$.

Suppose $b_0\not\equiv0$. Shrink the disk so that $b_0$ has no
zeros. Let $\xi(z)$ be any root of $A$ of multiplicity $k$.

At $u(z_0)=\xi(z_0)$ the two initial slopes are $-2b_0(z_0)$
and $0$. Each gives a holomorphic local solution, since
$b_0^2-A(z,u)$ is nonzero at this initial point.

For the first slope $S_u$ is holomorphic at $z_0$. If
$Q(z_0,\xi(z_0))=0$, then \eqref{eq:local-schwarzian} gives
$P(z_0,\xi(z_0))=0$, contrary to our choice of disk. Hence
$R(z,u)$ is holomorphic near $(z_0,\xi(z_0))$.

For the second slope, suppose that $\xi'(z_0)\ne0$. Then
$(u-\xi)'(z_0)=-\xi'(z_0)\ne0$, so $u-\xi$ has a simple zero
there. Thus $A(z,u(z))$ has a zero of order $k$. Since
\[
            u'(u'+2b_0)=-A(z,u),\qquad u'(z_0)+2b_0(z_0)\ne0,
\]
$u'$ has a zero of order $k$. In particular, this solution is
nonconstant and \eqref{eq:local-schwarzian} applies. But
\[
 \frac{u''}{u'}=\frac{k}{z-z_0}+O(1),\qquad
 S_u=-\frac{k(k+2)}{2(z-z_0)^2}
                  +O\left(\frac1{z-z_0}\right),
\]
contrary to the regularity of $R(z,u(z))$ at $z_0$.
Hence $\xi'(z_0)=0$ for every $z_0$ in the disk. All roots
are constant under the assumption $b_0\not\equiv0$.

By the sum of the roots, $c=a_2/(3a)$ is now constant.
Put $u=c+v^{-2}$. Then
\[
 \begin{aligned}
 (2v'-b_0v^3)^2
 &=b_0^2v^6-v^6 A(z,c+v^{-2})\\
 &=a+(3ac-a_2)v^2+O(v^4)=a+O(v^4).
 \end{aligned}
\]
Choose the square root and the initial value $v(z_0)=t$ as
before. Expanding and differentiating twice, we get
\[
 \begin{aligned}
 v'&=\frac{\sqrt a}{2}+\frac{b_0}{2}v^3+O(v^4),\\
 v''&=\left(\frac{\sqrt a}{2}\right)'
      +\frac{3b_0}{2}v^2v'+O(v^3)
      =\left(\frac{\sqrt a}{2}\right)'
      +\frac{3b_0\sqrt a}{4}v^2+O(v^3),\\
 v'''&=\left(\frac{\sqrt a}{2}\right)''
       +\frac{3b_0\sqrt a}{2}vv'+O(v^2)
       =\left(\frac{\sqrt a}{2}\right)''
       +\frac{3b_0a}{4}v+O(v^2).
 \end{aligned}
\]
It follows that
\[
 \begin{aligned}
 \frac{v''}{v'}&=\frac{a'}{2a}+O(v^2),\\
 \frac{v'''}{v'}&=\frac{a''}{2a}-\frac14\left(\frac{a'}a\right)^2
                   +\frac{3b_0\sqrt a}{2}v+O(v^2),\\
 S_v&=\frac{a''}{2a}-\frac58\left(\frac{a'}a\right)^2
                   +\frac{3b_0\sqrt a}{2}v+O(v^2),\\
 \left(\frac{v'}v\right)^2
    &=\frac{a}{4v^2}+\frac{b_0\sqrt a}{2}v+O(v^2).
 \end{aligned}
\]
By \eqref{eq:v-schwarzian}, with all coefficients on the right
evaluated at $z_0$,
\[
 R(z_0,c+t^{-2})=-\frac{3a}{8t^2}+\frac{a''}{2a}
 -\frac58\left(\frac{a'}a\right)^2+\frac{3b_0\sqrt a}{4}t+O(t^2).
\]
Again the left side is even in $t$. Its coefficient of $t$
gives $b_0(z_0)=0$, a contradiction. Thus $B(z,u)\equiv0$.

We now prove that the roots are constant when $B\equiv0$.
On the original disk write
\[
              (u')^2=-A(z,u)=a\prod_{j=1}^3(u-\xi_j(z)),
\]
where the roots are counted with multiplicity. Logarithmic
differentiation gives
\begin{equation}\label{eq:log-product}
 \frac{u''}{u'}=\frac{a'}{2a}
       +\frac12\sum_{j=1}^3\frac{u'-\xi_j'}{u-\xi_j}.
\end{equation}
Differentiating once more, we obtain
\begin{equation}\label{eq:root-schwarzian}
 \begin{aligned}
 S_u={}&\frac12\left(\frac{a'}a\right)'
     -\frac12\sum_{j=1}^3\frac{\xi_j''}{u-\xi_j}
     -\frac12\sum_{j=1}^3\frac{(u'-\xi_j')^2}{(u-\xi_j)^2}\\
 &+\frac{u''}{2}\sum_{j=1}^3\frac1{u-\xi_j}
       -\frac12\left(\frac{u''}{u'}\right)^2 .
 \end{aligned}
\end{equation}
By \eqref{eq:log-product}, the last two terms have sum
\[
 \begin{aligned}
 &\frac12\frac{u''}{u'}
  \left(u'\sum_{j=1}^3\frac1{u-\xi_j}-\frac{u''}{u'}\right)\\
 &\quad=\frac{(u')^2}{8}\left(\sum_{j=1}^3\frac1{u-\xi_j}\right)^2
 -\frac18\left(\frac{a'}a-\sum_{j=1}^3
                    \frac{\xi_j'}{u-\xi_j}\right)^2 .
 \end{aligned}
\]
Thus the only part of \eqref{eq:root-schwarzian} that changes
sign when $u'$ is replaced by $-u'$ is
\[
                  u'\sum_{j=1}^3\frac{\xi_j'}{(u-\xi_j)^2}.
\]
Fix $z_0$. For any initial value with $A(z_0,u)Q(z_0,u)\ne0$,
the two opposite slopes give the same $S_u(z_0)$ by
\eqref{eq:local-schwarzian}. Subtracting
the two values and dividing by twice the first slope gives
\[
              \sum_{j=1}^3\frac{\xi_j'(z_0)}
                              {(u-\xi_j(z_0))^2}=0
\]
as a rational identity in $u$. At a root $\xi$ of multiplicity
$k$, the coefficient of $(u-\xi(z_0))^{-2}$ is $k\xi'(z_0)$.
Hence every root is constant on the disk.

Write $e_1,e_2,e_3$ for these constants and put
$\Phi(u)=(u-e_1)(u-e_2)(u-e_3)$. By the identity theorem
applied to the coefficients, we have on $\C$
\begin{equation}\label{eq:separated}
             A(z,u)=-a(z)\Phi(u),\qquad (u')^2=a(z)\Phi(u).
\end{equation}
Here $\Phi'$ and $\Phi''$ denote ordinary polynomial derivatives.
Since
\[
 \sum_{j=1}^3\frac1{u-e_j}=\frac{\Phi'(u)}{\Phi(u)},\qquad
 \sum_{j=1}^3\frac1{(u-e_j)^2}
 =\left(\frac{\Phi'(u)}{\Phi(u)}\right)^2
  -\frac{\Phi''(u)}{\Phi(u)},
\]
\eqref{eq:root-schwarzian} and the sum computed above give
\begin{equation}\label{eq:binR}
 \begin{aligned}
 R(z,u)
 &=\frac12\left(\frac{a'}a\right)'
 -\frac18\left(\frac{a'}a\right)^2
 +\frac{(u')^2}{8}\left(
 \frac{4\Phi''(u)}{\Phi(u)}-3\left(\frac{\Phi'(u)}{\Phi(u)}\right)^2
 \right)\\
 &=\frac{a''}{2a}-\frac58\left(\frac{a'}a\right)^2
 +a\left(\frac{\Phi''(u)}2-\frac{3\Phi'(u)^2}{8\Phi(u)}\right).
 \end{aligned}
\end{equation}
The last expression is an identity for $R$ as a rational
function of $u$, since the initial value can vary as above.

If $e_1=e_2=e_3$, then
\[
 \left(\frac{\dd}{\dd z}\frac1{u-e_1}\right)^2
 =\frac{(u')^2}{(u-e_1)^4}=\frac{a(z)}{u-e_1}.
\]
This contradicts Lemma~\ref{lem:he}, since
$T(r,1/(u-e_1))=T(r,u)+O(1)$ and $a$ is small with respect to $u$.

Return to the given admissible solution. Choose $z_*$ where
$u$ is finite, $u'\ne0$ and $a$ is finite
and nonzero. Fix a local square root of $a$.

If $e_1,e_2,e_3$ are distinct, let
$e=(e_1+e_2+e_3)/3$ as in the theorem. The coefficient of
$(u-e)^2$ vanishes because $\sum_{j=1}^3(e-e_j)=0$. Thus
\[
 \begin{aligned}
 \left(\frac1{\sqrt{a(z)}}\frac{\dd}{\dd z}
                    \left(\frac{u-e}{4}\right)\right)^2
 &=\frac{(u-e_1)(u-e_2)(u-e_3)}{16}\\
 &=4\left(\frac{u-e}{4}\right)^3
        -g_2\left(\frac{u-e}{4}\right)-g_3 .
 \end{aligned}
\]
The roots $(e_j-e)/4$ are distinct, so $g_2^3-27g_3^2\ne0$.
The operator on the left differentiates with respect to the
local coordinate
\[
                 \int_{z_*}^z\sqrt{a(\zeta)}\,\dd\zeta .
\]
Lemma~\ref{lem:ell} now gives \eqref{eq:ell}.

If $r_0$ is the double root and $s_0$ the simple root, then
$u(z_*)\notin\{r_0,s_0\}$. Choose a local square root. By
\eqref{eq:separated},
\[
 \begin{aligned}
 \left(\frac{\dd}{\dd z}\sqrt{\frac{u-s_0}{r_0-s_0}}\right)^2
 &=\frac{(u')^2}{4(r_0-s_0)(u-s_0)}\\
 &=\frac{(r_0-s_0)a(z)}4
   \left(1-\frac{u-s_0}{r_0-s_0}\right)^2 .
 \end{aligned}
\]
Choosing the sign of the square root on the right gives
\[
 \frac{\dd}{\dd z}\operatorname{arctanh}
        \sqrt{\frac{u-s_0}{r_0-s_0}}
 =\frac12\sqrt{(r_0-s_0)a(z)}.
\]
Integrating and applying $\tanh$ gives
\[
 \sqrt{\frac{u-s_0}{r_0-s_0}}
 =\tanh\!\left(C+\frac12\int_{z_*}^{z}
            \sqrt{(r_0-s_0)a(\zeta)}\,\dd\zeta\right).
\]
Squaring yields \eqref{eq:double}.

In either case, continue the chosen square root along paths
avoiding the zeros and poles of $a$. The local formula agrees
with the given meromorphic function $u$ near $z_*$. Uniqueness
of continuation gives the same $u$ along every path. Thus the
formula is single-valued and extends meromorphically across the
excluded points. Moving the base point to any other point where
$a$ is finite and nonzero only changes $C$ after continuation
along a fixed path. The root multiplicities distinguish the two
cases.\qed

\section{Proof of Theorem~\ref{thm:classification}}

Let $w$ be an admissible solution of \eqref{eq:schwarzian}.
Apply Theorem~A. The first-order equations obtained there have
small coefficients by \cite[pp.~74--76]{Ishizaki97}. The Riccati
case gives \textup{(i)} and \eqref{eq:independent} gives
\textup{(ii)}.

In \eqref{eq:moving}, coprimality gives $P(z,-b)\not\equiv0$.
Lemma~\ref{lem:liu-small} with $m=1$ yields
\[
 w'=\alpha(w+b)^2+\beta(w+b)
    =\alpha w^2+(2\alpha b+\beta)w+\alpha b^2+\beta b .
\]
Since $\alpha,\beta,b$ are small with respect to $w$, this is
again \textup{(i)}.

It remains to consider \eqref{eq:e7}. By Theorem~A, there is a
constant $\tau$ such that $u=1/(w-\tau)$ satisfies the normalized
equation with \eqref{eq:degrees}. By Lemma~\ref{lem:mobius} and
the first main theorem,
\[
 S_u=S_w=R_0(z,\tau+1/u),\qquad T(r,u)=T(r,w)+O(1).
\]
Thus $w$ and $u$ have the same small functions. Substituting
$w=\tau+1/u$ and $w'=-u'/u^2$ in \eqref{eq:e7} and multiplying
by $u^4$ preserves smallness of the coefficients. The same holds
when we reduce the fraction $R_0(z,\tau+1/u)$, since this uses
only sums, products and quotients of small functions. Hence $u$ satisfies the hypotheses of
Theorem~\ref{thm:quadratic}. Returning to $w=\tau+1/u$ gives
\textup{(iii)}.\qed

\subsection*{AI Declaration}
The authors independently developed the proofs in their original
handwritten notes. They built on Ishizaki's classification~\cite{Ishizaki97}
and adapted Liu's method~\cite{Liu} in Lemma~\ref{lem:liu-small}.
They used GPT-6.1~sol to transcribe the notes from uploaded images,
assemble this preliminary draft, polish the English, and check for
possible errors. To avoid using the same symbol for different
quantities, GPT-6.1~sol also made provisional changes to the notation
and the definitions of some symbols. In the proof of
Theorem~\ref{thm:quadratic}, it helped derive and present the Laurent
expansions used to show that $B\equiv0$. The authors used AI for no other
calculations.

\end{document}